\documentclass[12pt,a4paper]{article}
\usepackage[T1]{fontenc}
\usepackage[utf8]{inputenc}
\usepackage{lmodern}
\usepackage[left=2.2cm,right=2.2cm,top=2.5cm,bottom=2.5cm]{geometry}
\usepackage{amsmath,amssymb,amsthm}
\usepackage{microtype}
\usepackage{titlesec}
\usepackage{graphicx}
\usepackage{xcolor}
\usepackage{float}
\usepackage[hidelinks,hyperfootnotes=false]{hyperref}
\titleformat{\section}{\large\bfseries}{\thesection.}{.75em}{}
\newtheorem{theorem}{Theorem}
\newtheorem{claim}{Claim}
\newtheorem{lemma}{Lemma}[section]
\newtheorem{conjecture}{Conjecture}
\theoremstyle{definition}
\newtheorem{definition}{Definition}[section]

\newenvironment{lst}
{\setlength{\leftmargini}{0.85\parindent}
	\begin{itemize}
		\setlength{\itemsep}{-1.1mm}}
	{\end{itemize}}

\newenvironment{wst}
{\setlength{\leftmargini}{1.5\parindent}
	\begin{itemize}
		\setlength{\itemsep}{-1.1mm}}
	{\end{itemize}}
\hypersetup{pdftitle={Hamiltonicity of 2-tough chordal graphs},pdfauthor={Na Chen and Yurui Tang}}
\begin{document}

	\title{Hamiltonicity of 2-tough chordal graphs}
	\author{Na Chen\qquad Yurui Tang\textsuperscript{*}}
	\date{\vspace{12.144bp}\small Department of Mathematics, East China Normal University,
		Shanghai, 200241, China}
	\maketitle
	\vspace{-3.509bp}

	% The original has an unnumbered email footnote followed by the
	% corresponding-author footnote, in this order.
	\begingroup
	\renewcommand{\thefootnote}{}
	\footnotetext{\emph{Email addresses:} na\_chen@126.com (N. Chen),
		tyr2290@163.com (Y. Tang).}
	\endgroup
	\begingroup
	\renewcommand{\thefootnote}{\ensuremath{*}}
	\footnotetext{Corresponding author.}
	\endgroup

	\begin{abstract}
		In 2002, Bauer, Broersma and Schmeichel asked whether every $2$-tough
chordal graph is hamiltonian. 
We answer their question by proving that
every $2$-tough chordal graph of order at least three is hamiltonian-connected,
which also confirms Huang's conjecture.
As a consequence, we prove that every $2$-tough graph of order at least three
is fractionally hamiltonian, settling a conjecture posed by Scheinerman and Ullman in 1997.

		\noindent\textbf{Keywords.} Toughness; hamiltonian-connected graph; Hamilton cycle;
		chordal graph

		\noindent\textbf{2020 Mathematics Subject Classification.} 05C45, 05C40, 05C42
	\end{abstract}
	\vspace{-1.315bp}

	\section{Introduction}\label{sec:introduction}
A \emph{Hamilton path} is a path containing every vertex of a graph.
A \emph{Hamilton  cycle} is a cycle containing every vertex of a graph.
	 A graph is \emph{hamiltonian} if it contains a Hamilton cycle. It is \emph{hamiltonian-connected}
	if every two distinct vertices are the endpoints of a Hamilton path. 
    Hamiltonicity is a central notion in graph theory. Finding sufficient conditions for the existence of a Hamilton cycle is a topic of significant interest.
  The \emph{toughness} of a noncomplete graph $G$ is the minimum,
over all $X\subseteq V(G)$ for which $G-X$ has at least two
components, of the ratio of $|X|$ to the number of components
of $G-X$. Complete graphs have infinite toughness. A graph is
\emph{$t$-tough} if its toughness is at least $t$. Every hamiltonian graph is $1$-tough. Chv\'atal \cite{C} posed the following conjecture.

	\begin{conjecture}[Chv\'atal~{\cite{C}}]\label{conj:toughness}
		There exists a constant $t_0$ such that every $t_0$-tough graph of
		order at least three is hamiltonian.
	\end{conjecture}

	Conjecture \ref{conj:toughness} has motivated extensive work. See the survey of Bauer, Broersma and Schmeichel \cite{BBS}.
	In 1985, Enomoto, Jackson, Katerinis and Saito \cite{EJKS} proved
that every $2$-tough graph of order at least three has a $2$-factor.
In 1993, Broersma, van den Heuvel, Jung and Veldman \cite{BHJV}
proved that, for every fixed $t>0$, the circumference of a
$2$-connected $t$-tough graph of order $n$ is at least
$(2-o(1))\log n/\log\log n$, and conjectured that this bound
could be improved to $\Omega(\log n)$.
Recently, Shan \cite{S26} confirmed this conjecture by proving
that every $2$-connected $t$-tough graph of order $n$ has
circumference at least $\lceil\log_k((k-1)n+1)\rceil$,
where $k=\lceil 1/t\rceil+2$. Segal and Verstraete~\cite{SV26a} improved Shan's
lower bound to $(2-o(1))\log n/\log(1+1/t)$ for every
fixed $t>0$, and subsequently showed in \cite{SV26b}
that the circumference of a $15$-tough graph of order
$n$ is $\Omega(n^{9/176})$. Conjecture \ref{conj:toughness} remains open.

	Several results on the hamiltonicity of tough graphs
involve forbidden induced subgraphs. In 1978, Jung \cite{J} proved that every $1$-tough $P_4$-free
graph of order at least three is hamiltonian.
Shan \cite{S20,S21} proved that every $3$-tough
$2K_2$-free graph and every $15$-tough $(P_2\cup P_3)$-free graph
of order at least three is hamiltonian.
In 2022, Ota and Sanka \cite{OS} lowered
the toughness bound for $2K_2$-free graphs from $3$ to $2$ and
conjectured that $3/2$-toughness suffices. Fan and Liu \cite{FL26} recently
confirmed this conjecture.
Xu, Li and Zhou \cite{XLZ} studied the hamiltonicity of $1$-tough
$(P_2\cup kP_1)$-free graphs. Liu \cite{L26} proved that, for each
positive integer $k$, every $2k$-connected $(P_2\cup kP_1)$-free
graph with toughness greater than one is hamiltonian-connected.
In 2013, Nikoghosyan \cite{N13} conjectured that every $1$-tough
$(P_4\cup P_1)$-free graph of order at least three is hamiltonian.
Lu, Wu and Zhou \cite{LWZ} proved that toughness seven suffices
for this class of graphs. Recently, Chen \cite{C26} confirmed
Nikoghosyan's conjecture.

	A graph is \emph{chordal} if it has no induced cycle of length at least
	four. In 1998, Chen, Jacobson, K\'ezdy and Lehel \cite{CJKL}
proved that every $18$-tough chordal graph of order at least
three is hamiltonian. B\"ohme, Harant and
Tk\'a\v{c} \cite{BHT} showed that for chordal planar graphs
of order at least three, toughness greater than one suffices
for hamiltonicity. However, Bauer, Broersma and Veldman \cite{BBV} constructed
nontraceable chordal graphs with toughness arbitrarily close to 7/4
from below. In 2002, Bauer, Broersma and
Schmeichel \cite{BBS02} asked whether every 2-tough chordal
graph is hamiltonian.
Using Aharoni and Haxell's hypergraph extension of Hall's theorem \cite{AH},
Kabela and Kaiser  \cite{KK} proved in 2017 that every $10$-tough chordal
graph of order at least three is hamiltonian-connected.
Recently, Huang \cite{H26} improved the sufficient toughness bound from 10 to 5 and
conjectured that toughness two suffices for this stronger property.

Our main result is the following theorem, which answers a question
posed by Bauer, Broersma and Schmeichel and confirms Huang's conjecture.

	\begin{theorem}\label{thm:main}
		Every $2$-tough chordal graph of order at least three is hamiltonian-connected.
	\end{theorem}

	Section \ref{sec:preliminaries} introduces admissibility and allocations
	and recalls the matching and clique tree results used in the proof.
	In Section \ref{sec:main-proof}, we prove a Hamilton path theorem with
	a prescribed endpoint and use it to prove Theorem \ref{thm:main}.
	In Section \ref{sec:fractional}, we apply Theorem \ref{thm:main} to the
	fractional Hamiltonicity conjecture of Scheinerman and Ullman.

\section{Preliminaries}\label{sec:preliminaries}
For a graph $G$, let $V(G)$ and $E(G)$ denote its vertex set and edge set, respectively. The order of $G$ is $|V(G)|$. 
For $U\subseteq V(G)$, let $G[U]$ denote the subgraph of $G$ induced by $U$,
let $G-U=G[V(G)\setminus U]$, and let $G-u=G-\{u\}$ for $u\in V(G)$.
Let $\mathcal{C}(G)$ be the set of components of $G$, let $c(G)=|\mathcal{C}(G)|$, and let $N_G(U)$
be the set of vertices outside $U$ with a neighbor in $U$. For $v\in V(G)$, write $N_G(v) = N_G(\{v\})$.
For disjoint
vertex sets $U,W$, let $[U,W]$ denote the set of edges with an endpoint
in each set. A $(u,v)$-path has endpoints $u$ and $v$.  For sets
$X,Y$, let $X\triangle Y=(X\setminus Y)\cup(Y\setminus X)$.
Let $H$ be a bipartite graph with bipartition $(A,B)$. We call $A$
the \emph{left} of $H$ and $B$ the \emph{right} of $H$.
For an edge $xy$ of a matching $M$, we call $x$ and $y$
\emph{partners} in $M$.

Let $B,R\subseteq V(G)$ be disjoint with $|R|\le1$. We call $B$ the
\emph{boundary}, $R$ the \emph{root set}, and $r$ the \emph{root} if
$R=\{r\}$. For $X\subseteq V(G)$ and $C\in\mathcal{C}(G-X)$, let
$$
w(C;B,R)=
\begin{cases}
	2, & \text{if } V(C)\cap B=\emptyset
	\text{ and } V(C)\cap R=\emptyset,\\
	1, & \text{if } V(C)\cap B=\emptyset
	\text{ and } V(C)\cap R\ne\emptyset,\\
	0, & \text{otherwise.}
\end{cases}
$$
The total weight of the components of $G-X$ is
$w(G-X;B,R)=\sum_{C\in\mathcal{C}(G-X)}w(C;B,R)$.

The following lemma bounds the change in weight when we add a vertex
to the boundary.

\begin{lemma}\label{lem:weight-boundary}
	Let $G$ be a graph, let $B,R\subseteq V(G)$ be disjoint with $|R|\le1$,
	and let $z\in V(G)\setminus B$. Then for every $X\subseteq V(G)$,
	\begin{equation}\label{eq:weight-boundary}
		0\le w(G-X;B,R)-w(G-X;B\cup\{z\},R\setminus\{z\})
		\le 2-|\{z\}\cap R|.
	\end{equation}
	The first inequality becomes equality if and only
	if $z\in X$ or $z$ lies in a component of $G-X$ that contains a vertex
	of $B$.
\end{lemma}

\begin{proof}
	Fix $X\subseteq V(G)$ and let
	$f=w(G-X;B,R)-w(G-X;B\cup\{z\},R\setminus\{z\})$.
	For each $C\in\mathcal{C}(G-X)$ with $z\notin V(C)$, we have
	$V(C)\cap B=V(C)\cap(B\cup\{z\})$ and
	$V(C)\cap R=V(C)\cap(R\setminus\{z\})$. Hence
	$w(C;B,R)-w(C;B\cup\{z\},R\setminus\{z\})\ne0$ only if
	$z\in V(C)$.

	If $z\in X$, then $f=0$. Suppose $z\notin X$ and let $C'$
	be the component of $G-X$ containing $z$. Since $z\in V(C')$,
	we have $w(C';B\cup\{z\},R\setminus\{z\})=0$ and hence
	$f=w(C';B,R)$. If $V(C')\cap B\ne\emptyset$, then $f=0$.
	If $V(C')\cap B=\emptyset$, since $\{z\}\cap R\subseteq V(C')\cap R$,
	$$
	1\le f=2-|V(C')\cap R|\le 2-|\{z\}\cap R|.
	$$
\end{proof}

\begin{definition}\label{def:admissible}
	Let $G$ be a graph, let $B\subseteq V(G)$, and let
	$R\subseteq V(G)\setminus B$ with $|R|\le1$. We say that $G$ is
	\emph{$(B,R)$-admissible} if $	|X|\ge w(G-X;B,R)$
	for every $X\subseteq V(G)$.
\end{definition}

If $B$ is a nonempty clique, then a $(B,R)$-admissible graph $G$ is connected by taking $X=\emptyset$.
If $B=R=\emptyset$, then 
the admissibility inequality for any cut-set $X$
is $|X|\ge 2c(G-X)$, which implies that $G$ is $2$-tough.

\begin{definition}\label{def:allocation}
	Let $K$ be a clique of a graph $G$, let $D_1,\dots,D_m$ be the
	components of $G-K$, and let $R\subseteq V(G)\setminus K$ with
	$|R|\le1$. An \emph{allocation at $K$ for $R$} is a partition
	$(B_0,B_1,\dots,B_m)$ of $K$ such that $G[V(D_i)\cup B_i]$ is
	$(B_i,R\cap V(D_i))$-admissible for $1\le i\le m$. For each
	$i\ge1$, we \emph{assign} $B_i$ to $D_i$. The unassigned
	vertices form $B_0$, which may be empty. We omit $R$ from the
	term when $R=\emptyset$.

	The \emph{parts} of an allocation are the subgraphs
	$G[V(D_i)\cup B_i]$ for $1\le i\le m$ and the subgraphs
	$G[\{v\}]$ for $v\in B_0$. For $A\subseteq K$ with
	$|A|\ge2$, an allocation \emph{separates $A$} if the vertices of
	$A$ lie in at least two parts.
\end{definition}

We use Hall's theorem to find matchings.

\begin{lemma}[Hall~{\cite{H35}}]\label{lem:hall}
	Let $F$ be a bipartite graph with bipartition $(U,W)$. Then $F$ has
	a matching saturating $U$ if and only if $|N_F(X)|\ge |X|$ for every
	$X\subseteq U$.
\end{lemma}

For a graph $F$, let $\nu(F)$ denote the size of a maximum matching.
The following form of Hall's theorem counts the unmatched vertices
in the left of a bipartite graph.

\begin{lemma}\label{lem:hall-deficiency}
	Let $F$ be a bipartite graph with bipartition $(L,V)$, let
	$X,Y\subseteq V$ be disjoint, and let $U=L\setminus N_F(X)$. Then
	\begin{equation}\label{eq:component-hall}
		|U|-\nu(F[U\cup Y])
		=\max_{S\subseteq Y}
		\left(|L\setminus N_F((Y\setminus S)\cup X)|-|S|\right).
	\end{equation}
\end{lemma}

\begin{proof}
	Let $f$ be the maximum in \eqref{eq:component-hall}.
	For each $S\subseteq Y$, the vertices of
	$L\setminus N_F((Y\setminus S)\cup X)$ belong to $U$ and
	have all their neighbors in $Y$ in the set $S$. Hence, there are at most
	$|S|$ in  $L\setminus N_F((Y\setminus S)\cup X)$ that can be matched in $F[U\cup Y]$. By maximizing
	over $S$, we have that $|U|-\nu(F[U\cup Y])\ge f$.

	If $S=\emptyset$, then $|L\setminus N_F((Y\setminus S)\cup X)|-|S|$ is nonnegative and hence $f\ge0$.
	For $Z\subseteq U$, let $S=N_F(Z)\cap Y$. Note that there exists no vertex of $Z$ that
	has a neighbor in $(Y\setminus S)\cup X$. Therefore,
	$f\ge |Z|-|S|$. 
    We obtain a new bipartite graph $F'$ by adding $f$ vertices to the right of
	$F[U\cup Y]$ and joining these vertices to every vertex of $U$. Now, for each nonempty $Z\subseteq U$, $|N_{F'}(Z)|=|N_F(Z)\cap Y|+f\ge |Z|$.
	By Lemma \ref{lem:hall}, $F'$ has a matching saturating
	$U$. Thus, by deleting the added vertices, we have that $\nu(F[U\cup Y])\ge |U|-f$, that is, $|U|-\nu(F[U\cup Y])\le f$. This completes the proof.
\end{proof}

\begin{definition}
    A \emph{tree representation} of a graph $G$ is a pair
    $(T,\mathcal{F})$, where $T$ is a tree and
    $\mathcal{F}=(F_v)_{v\in V(G)}$ is a family of subtrees of $T$
    such that, for distinct $u,v\in V(G)$, we have $uv\in E(G)$
    if and only if $V(F_u)\cap V(F_v)\ne\emptyset$.

    A \emph{clique tree} of a connected chordal graph $G$ is the
    tree $T$ in a tree representation $(T,\mathcal{F})$ of $G$
    in which the vertices of $T$ are precisely the maximal
    cliques of $G$ and, for each $v\in V(G)$, the maximal cliques
    containing $v$ induce $F_v$. We call the vertices of a clique
    tree \emph{blocks}.
\end{definition}

Every chordal graph admits a tree representation, see \cite{G}.
For a connected chordal graph, this representation can be chosen
with $T$ a clique tree, see \cite{BP}.

Let $T$ be a clique tree of a connected chordal graph $G$. Note that each block is a subset of $V(G)$ and a vertex of $T.$
If two blocks $Q_1$ and $Q_2$ contain a vertex $v\in V(G)$,
then both belong to the subtree $F_v$. Thus the unique
$(Q_1,Q_2)$-path in $T$ lies in $F_v$, and every block on
this path contains $v$. 

For a clique $A\subseteq V(G)$, let $F_A$ be the subgraph of
$T$ induced by the blocks containing every vertex of $A$.
For a nonempty connected subgraph $D$ of $G$, let $T_D$ be
the subgraph of $T$ induced by the blocks containing at least
one vertex of $D$. For a single vertex $v\in V(G)$,  $F_v=F_{\{v\}}=T_{G[\{v\}]}$.

A clique tree has the following properties.
\begin{lemma}\label{lem:clique-tree-properties}
	Let $T$ be a clique tree of a connected chordal graph $G$.
	For every nonempty connected subgraph $D$ of $G$, the blocks
	containing at least one vertex of $D$ induce a nonempty subtree
	of $T$. Consequently, for every clique $K$ of $G$, the blocks
	containing $K$ induce a nonempty subtree of $T$.
\end{lemma}

\begin{proof}
Let $D$ be a nonempty connected subgraph of $G$. By the
definition of $T_D$, we have
$V(T_D)=\bigcup_{v\in V(D)}V(F_v)$.
Since every vertex of $D$ belongs to a maximal clique,
$T_D$ is nonempty. For every edge
$uv\in E(D)$, some maximal clique contains both $u$ and
$v$. Hence, $F_u\cap F_v\ne\varnothing$. Since $D$ is connected, the union of the subtrees
$F_v$ over all $v\in V(D)$ is connected. Hence $T_D$ is a nonempty subtree of $T$.

Let $K$ be a clique of $G$.
Since $K$ is contained in a maximal clique, at least one block
of $T$ contains $K$. Thus $V(F_K)=\bigcap_{v\in K}V(F_v)$
is nonempty. Since a nonempty intersection of subtrees of a tree
is connected, $F_K$ is a nonempty subtree of $T$.
\end{proof}

\begin{figure}[htbp]
	\centering
	\includegraphics{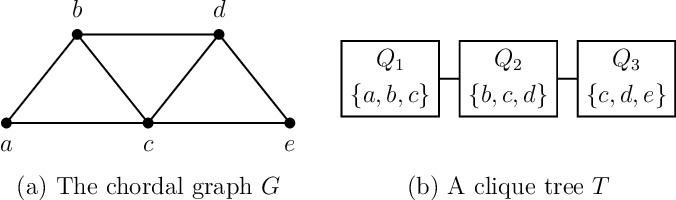}
	\par\vspace{0.45cm}
	\caption{A chordal graph $G$ and its clique tree $T$.}
	\label{fig:clique-tree}
\end{figure}

Figure  \ref{fig:clique-tree} shows a clique tree $T$ of $G$.

\begin{lemma}\label{lem:clique-separator}
	Let $T$ be a clique tree of a connected chordal graph $G$, let
	$Q_1Q_2$ be an edge of $T$, and let $J=Q_1\cap Q_2$. For
	$i\in\{1,2\}$, let $T_i$ be the component of $T-Q_1Q_2$
containing $Q_i$ and let
	$W_i=\left(\bigcup_{Q\in V(T_i)} Q\right)\setminus J$.
	Then $W_1$ and $W_2$ partition $V(G)\setminus J$ and $[W_1,W_2]=\emptyset$.
\end{lemma}

\begin{proof}
	Every vertex of $G$ is contained in a block, and hence
	$W_1\cup W_2=V(G)\setminus J$. Since $Q_1$ and $Q_2$ are
	distinct maximal cliques, $Q_i\setminus J$ is a nonempty
	subset of $W_i$ for each $i\in\{1,2\}$.

	Suppose that $v\in W_1\cap W_2$. For $i\in\{1,2\}$, choose a
	block $P_i\in V(T_i)$ containing $v$. Recall that 
	every block of the $(P_1,P_2)$-path in $T$ contains $v$. Since the path contains the edge $Q_1Q_2$, we have that
	$v\in Q_1\cap Q_2=J$, which contradicts $v\in W_1\cap W_2$.
	Thus $W_1,W_2$ partition $V(G)\setminus J$.

	Suppose that $uv\in[W_1,W_2]$. Since every edge of $G$ belongs
to a maximal clique, there is a block $P$ containing $uv$.
By symmetry, we may assume that $P\in V(T_1)$. Since
$u,v\notin J$, both vertices belong to $P\setminus J\subseteq W_1$, a contradiction to $v\in W_2$.
\end{proof}

A vertex is \emph{simplicial} if its neighbors form a clique. 

\begin{lemma}[Dirac, see Blair and Peyton~{\cite{BP}}]\label{lem:dirac}
	Let $G$ be a nonempty chordal graph. Then $G$ has a simplicial vertex. Moreover, if $G$ is noncomplete, then it has two nonadjacent
		simplicial vertices.
\end{lemma}

\section{Proof of Theorem \ref{thm:main}}\label{sec:main-proof}

We derive Theorem \ref{thm:main} from the following result on Hamilton
paths with a prescribed endpoint.

\begin{theorem}\label{thm:rooted}
	Let $G$ be a $(B,R)$-admissible chordal graph, where $B$ is a clique of size at least
	$2-|R|$ and $R\subseteq V(G)\setminus B$ has size at most one. Then the following hold.
	\begin{wst}
		\item[(i)] If $R=\emptyset$, then for every $a\in B$ there is a Hamilton $(a,b)$-path
		for some $b\in B\setminus\{a\}$.
		\item[(ii)] If $R=\{r\}$, then there is a Hamilton $(r,b)$-path for some $b\in B$.
	\end{wst}
\end{theorem}

\begin{figure}[H]
	\centering
	\includegraphics[width=\linewidth]{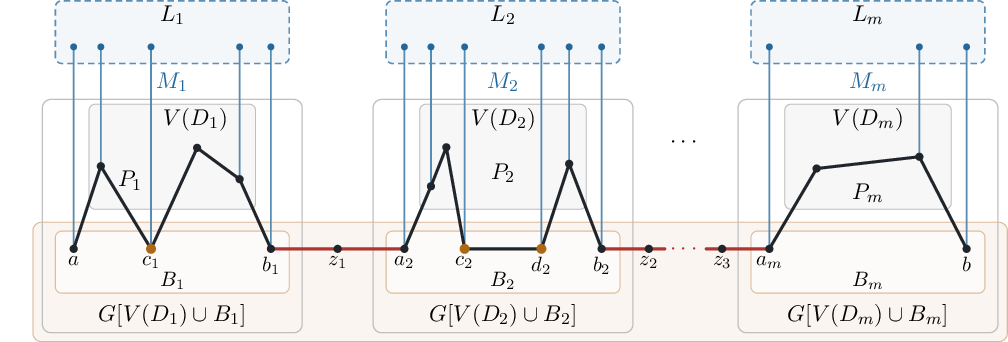}
	\caption{A Hamilton path in $G$.
}
	\label{fig:allocation-path}
\end{figure}

Figure \ref{fig:allocation-path} shows that a Hamilton path in a $(B,\emptyset)$-admissble graph $G$. Here $L=\bigcup_{i=1}^m L_i$, $K=\bigcup_{i=0}^m B_i$, and $P_i$ is a
Hamilton $(a_i,b_i)$-path in $G[V(D_i)\cup B_i]$, with $a_1=a$ and $b_m=b$. $M_i$ consists of the edges of $M$ incident with $L_i$. Each of
$z_1,z_2,z_3$ belongs to $B_0$ and forms a singleton part.

\medskip
\vspace{4mm}
\noindent\textbf{Proof idea.}
We prove Theorem \ref{thm:rooted} by induction on the order of $G$.
Suppose that an allocation at a clique $K$ containing $B$ and
disjoint from $R$ puts the prescribed endpoint and some $b\in B$
in different parts. Each part then has smaller order. By induction, we obtain some Hamilton paths in the nonsingleton parts, and edges of $K$
join these paths and the singleton vertices into the required
Hamilton path.

For a fixed $K$, let $D_1,\dots,D_m$ be the components of $G-K$.
Lemma \ref{lem:model} gives a bipartite graph $F_i$ with left
$L_i$ and right $V(D_i)\cup K$ for each $i$. Taking the $L_i$
pairwise disjoint, we combine the $F_i$ into a bipartite graph
$F$ with left $L=\bigcup_{i=1}^m L_i$ and right $V(G)$.
Lemma \ref{lem:allocation} applies Hall's theorem to obtain a
matching of $F$ saturating $L$. Given any such matching $M$,
let $B_i(M)$ consist of the vertices of $K$ matched to $L_i$
for $1\le i\le m$, and let $B_0(M)$ consist of the unmatched
vertices of $K$. By Lemma \ref{lem:model}(iii), the edges of
$M$ incident with $L_i$ certify the admissibility of
$G[V(D_i)\cup B_i(M)]$. Thus $(B_0(M),\dots,B_m(M))$ is an
allocation at $K$.
An allocation $(B_0,\dots,B_m)$ at $K$ also yields a matching
in the same graph $F$. By Lemma \ref{lem:model}(iii), for each
$i\ge1$ there is a matching from $L_i$ into $V(D_i)\cup B_i$
in $F_i$. These matchings use pairwise disjoint vertex sets,
and their union is a matching $M$ of $F$ saturating $L$. Note that
the allocation induced by $M$ satisfies $B_i(M)\subseteq B_i$
for each $1\le i\le m$.

For (i), it suffices to find an allocation separating $B$.
Lemma \ref{lem:fixed} uses matching exchanges in $F$ and the
allocations induced by the resulting matchings. It shows that if
no allocation at $K$ separates $B$, then every allocation there
assigns all of $B$ to the same component of $G-K$.
Lemma \ref{lem:separate} uses this conclusion in a clique tree to
find a clique containing $B$ that admits an allocation separating
$B$. For (ii), if $B\cup\{r\}$ is a clique,
Lemma \ref{lem:weight-boundary} gives $(B\cup\{r\},\emptyset)$-admissibility,
and we apply (i) to $G$ with prescribed endpoint $r$. If $r$ has
a nonneighbor in $B$, an edge of a clique tree and the
neighborhood condition in Lemma \ref{lem:allocation} give
an allocation in which $r$ and some $b\in B$ lie in different parts.

\medskip
\vspace{4mm}

For a clique $K$ and a component $D$ of $G-K$, the next lemma constructs
one bipartite graph for a fixed root set $R$ and all choices of boundary
$B\subseteq K$. 

\begin{lemma}\label{lem:model}
    Let $K$ be a clique of a chordal graph $G$, let $D$ be a component
    of $G-K$, and let $R\subseteq V(D)$ with $|R|\le1$. There is a
    bipartite graph $F$ with bipartition $(L,V(D)\cup K)$ satisfying
    the following properties.
    \begin{lst}
        \item[(i)] Every vertex of $K\setminus N_G(V(D))$ is isolated in $F$.
        \item[(ii)] For every $B\subseteq K$, let $U=L\setminus N_F(B)$. Then
        \begin{equation}\label{eq:deficiency}
            |U|-\nu(F[U\cup V(D)])
            =\max_{Y\subseteq V(D)}
            \left(w(G[V(D)\cup B]-Y;B,R)-|Y|\right).
        \end{equation}
        \item[(iii)] For every $B\subseteq K$, the graph
        $G[V(D)\cup B]$ is $(B,R)$-admissible if and only if
        $F[L\cup V(D)\cup B]$ has a matching saturating $L$.
    \end{lst}
\end{lemma}

\begin{proof}
	We first prove (i) and (ii) by induction on $|V(D)|$.
	Let $S=N_G(V(D))\subseteq K$. If $V(D)=\{z\}$, let $L$ be a set
	of $2-|R|$ vertices disjoint from $V(G)$. Define $F$ to be a bipartite graph  with bipartition $(L,V(D)\cup K)$ and edge set $	E(F)=\{\ell x\mid \ell\in L,\ x\in S\}.$
	Thus, every vertex of
	$K\setminus S$ is isolated, which proves (i).

	Fix $B\subseteq K$ and let $U=L\setminus N_F(B)$. Since $z$ is
	isolated and $U$ is independent in $F$, we have
	$\nu(F[U\cup V(D)])=0$. Thus the left side of
	\eqref{eq:deficiency} equals $|U|$.

	If $Y=\{z\}$, then $G[V(D)\cup B]-Y=G[B]$. For each
	$C\in\mathcal{C}(G[B])$, we have $V(C)\subseteq B$ and
	hence $w(C;B,R)=0$. Thus $w(G[V(D)\cup B]-Y;B,R)-|Y|=-1$.
	If $Y=\emptyset$, let $C$ be the component of $G[V(D)\cup B]$
	containing $z$. Every other component $C'$ contains a vertex
	of $B$, and hence $w(C';B,R)=0$. If $B\cap S=\emptyset$, then
	$V(C)=\{z\}$ and $w(C;B,R)=2-|R|$, since $R\subseteq\{z\}$.
	If $B\cap S\ne\emptyset$, then $V(C)\cap B\ne\emptyset$ and
	$w(C;B,R)=0$. Thus the value for $Y=\emptyset$ is
	$w(C;B,R)=|U|$, since $U=L$ when $B\cap S=\emptyset$ and
	$U=\emptyset$ otherwise. Since $|U|\ge0$, the maximum over
	$Y\subseteq V(D)$ is $|U|$, which proves (ii).

	Next let $|V(D)|\ge2$ and suppose that (i) and (ii) hold for components
	of order less than $|V(D)|$.

	\begin{claim}\label{claim:model-neighbor}
		There is a vertex $z\in V(D)$ that is adjacent to every vertex of $S$.
	\end{claim}

	\begin{proof}[Proof of Claim \ref{claim:model-neighbor}]
		Choose a nonempty connected induced subgraph $D'$ of $D$  such that every vertex of $S$ has a neighbor in
		$D'$. Subject to this, we choose $D'$ with $|V(D')|$ as small as possible.
        Suppose $|V(D')|\ge2$. We show that there is a
		simplicial vertex $x\in V(D')$. If $G[V(D')\cup S]$ is complete, every
		vertex is simplicial. Otherwise, by Lemma \ref{lem:dirac}, it
		has two nonadjacent simplicial vertices. Since  $S$ is a clique, there is at least one simplicial vertex $x\in D'$.

		Choose a neighbor $y$ of $x$ in $D'$. Since $x$ is a simplicial vertex, $D'-x$ is connected and $y$ is adjacent to
		every neighbor of $x$ in $S$. Thus each vertex of $S$ has a
		neighbor in $D'-x$, which contradicts the choice of $D'$. Thus $|V(D')|=1$, and the unique
		vertex $z$ of $D'$ is adjacent to all of $S$. This completes the proof.
	\end{proof}

	Choose $z$ as in Claim \ref{claim:model-neighbor}, and let
	$D_1,\dots,D_m$ be the components of $D-z$. These are the components
	of $G[V(D)\cup S]-(S\cup\{z\})$, where $S\cup\{z\}$ is a clique.
	By the induction hypothesis with this clique and root sets
	$R_j=R\cap V(D_j)$, we obtain bipartite graphs $F_j$ with
	bipartitions $(L_j,V(D_j)\cup S\cup\{z\})$. Choose the $L_j$
	pairwise disjoint and disjoint from $V(D)\cup K$. Let
	$L_0=\bigcup_{j=1}^m L_j$. Define $F_0$ to be the bipartite graph
	with bipartition $(L_0,V(D)\cup K)$ and edge set
	$E(F_0)=\bigcup_{j=1}^m E(F_j)$. Every vertex of $K\setminus S$
	is isolated in $F_0$.

	\begin{claim}\label{claim:model-deficiency}
		For every $B\subseteq S$, let $U_0=L_0\setminus N_{F_0}(B)$.
		Then
		\begin{equation}\label{eq:model-f0}
			|U_0|-\nu(F_0[U_0\cup V(D)])
			=\max_{Y\subseteq V(D)}
			\left(w(G[V(D)\cup B]-Y;B\cup\{z\},R\setminus\{z\})-|Y|\right).
		\end{equation}
	\end{claim}

	\begin{proof}[Proof of Claim \ref{claim:model-deficiency}]
    Fix $B\subseteq S$. For $Z\subseteq V(D)$, let
    $$
    f(Z)=|L_0\setminus N_{F_0}((V(D)\setminus Z)\cup B)|-|Z|.
    $$
    Choose $Z,Z'\subseteq V(D)$ maximizing $f$ subject to $z\notin Z$
    and $z\in Z'$, respectively. Let $M=f(Z)$ and $M'=f(Z')$.
    By \eqref{eq:component-hall} for $F_0$ with $(X,Y)$ replaced by
    $(B,V(D))$, the left side of \eqref{eq:model-f0} equals
    $\max_{X\subseteq V(D)} f(X)=\max\{M,M'\}$.

Let $B_z=B\cup\{z\}$. For each $j$, let $Z_j=Z\cap V(D_j)$
and $Z'_j=Z'\cap V(D_j)$. By the construction of $F_0$, we have
$N_{F_0}(X)=N_{F_j}(X)$ for every $X\subseteq L_j$.
Since $L_j\subseteq L_0$, we have
$$L_j\cap(L_0\setminus N_{F_0}((V(D)\setminus Z)\cup B))
=L_j\setminus N_{F_j}((V(D_j)\setminus Z_j)\cup B_z)$$
and 
$$L_j\cap(L_0\setminus N_{F_0}((V(D)\setminus Z')\cup B))
=L_j\setminus N_{F_j}((V(D_j)\setminus Z'_j)\cup B).$$
The sets $L_1,\dots,L_m$ partition $L_0$. Since
$V(D_1),\dots,V(D_m)$ partition $V(D)\setminus\{z\}$, we have
$|Z|=\sum_{j=1}^m|Z_j|$ and $|Z'|=1+\sum_{j=1}^m|Z'_j|$. For each $j$ and $Q\in\{B,B_z\}$, let
$$
g_j(Q)=\max_{X\subseteq V(D_j)}
\left(|L_j\setminus N_{F_j}((V(D_j)\setminus X)\cup Q)|-|X|\right).
$$
For any $X\subseteq V(D_j)$, since $z\notin Z$ and
$z\notin V(D_j)$, the set $(Z\setminus V(D_j))\cup X$
contains no $z$. If we replace $Z$ by this set, only the
$j$th term can change. By the choice of $Z$, that term
equals $g_j(B_z)$.
Similarly, since $z\in Z'$ and $z\notin V(D_j)$,
$(Z'\setminus V(D_j))\cup X$ contains $z$ for every such $X$.
The same argument shows that the $j$th term for $Z'$ equals
$g_j(B)$.
Hence
\begin{equation}\label{eq:model-case-split}
    M=\sum_{j=1}^m g_j(B_z)\quad\text{and}\quad
    M'=\sum_{j=1}^m g_j(B)-1.
\end{equation}

Fix $Q\in\{B,B_z\}$ and let $U_j=L_j\setminus N_{F_j}(Q)$.
By \eqref{eq:component-hall} for $F_j$ with 
$(Q,V(D_j))$, we have
$g_j(Q)=|U_j|-\nu(F_j[U_j\cup V(D_j)])$. By the induction
hypothesis for (ii),
\begin{equation}\label{eq:model-case-weight}
    g_j(Q)=\max_{Y_j\subseteq V(D_j)}
    \left(w(G[V(D_j)\cup Q]-Y_j;Q,R_j)-|Y_j|\right).
\end{equation}

For each such $Q$, consider the sets $Y\subseteq V(D)$ for which
$z\in Y$ if and only if $Q=B$. For each such $Y$, let
$Y_j=Y\cap V(D_j)$ for each $j$. The vertices of $B_z$ remaining
after deleting $Y$ are precisely those of $Q$. Since there are
no edges between distinct $D_j$, the components of
$G[V(D)\cup B]-Y$ disjoint from $B_z$ are precisely the components
of the graphs $G[V(D_j)\cup Q]-Y_j$ disjoint from $Q$. For each $j$, any such component $C$ contained in $D_j-Y_j$
satisfies $V(C)\cap(R\setminus\{z\})=V(C)\cap R_j$. Thus
$$
w(G[V(D)\cup B]-Y;B_z,R\setminus\{z\})
=\sum_{j=1}^m w(G[V(D_j)\cup Q]-Y_j;Q,R_j).
$$
Conversely, given any sets $Y_j\subseteq V(D_j)$, let
$Y=\bigcup_{j=1}^m Y_j$ if $Q=B_z$ and
$Y=\{z\}\cup\bigcup_{j=1}^m Y_j$ if $Q=B$.
In either case, $Y\cap V(D_j)=Y_j$ for each $j$ and
$|Y|=\sum_{j=1}^m|Y_j|+|\{z\}\cap Y|$. Thus, by
\eqref{eq:model-case-weight}, the maximum in
\eqref{eq:model-f0} among sets $Y$ with $z\notin Y$ is
$\sum_{j=1}^m g_j(B_z)$, and the maximum among sets $Y$
with $z\in Y$ is $\sum_{j=1}^m g_j(B)-1$.
By \eqref{eq:model-case-split}, the right side of
\eqref{eq:model-f0} equals $\max\{M,M'\}$, which proves the claim.
	\end{proof}

	Let
\begin{equation}\label{eq:model-added}
    q=\max_{Y\subseteq V(D)}\bigl(w(D-Y;\emptyset,R)-|Y|\bigr)
    -\max_{Y\subseteq V(D)}\bigl(w(D-Y;\{z\},R\setminus\{z\})-|Y|\bigr).
\end{equation}
For each $Y\subseteq V(D)$, \eqref{eq:weight-boundary} with $B=\emptyset$ and $X=Y$
places the first maximand in \eqref{eq:model-added} between the second and the second
plus $2-|R\cap\{z\}|$. Taking maxima gives $0\le q\le
2-|R\cap\{z\}|$.

Let $L'$ be a set of $q$ vertices disjoint from $V(F_0)$. Let $L=L_0\cup L'$. Define $F$ to be the bipartite graph with
bipartition $(L,V(D)\cup K)$ and edge set
$E(F)=E(F_0)\cup\{\ell s\mid \ell\in L',\,s\in S\}$.
Note that every vertex of $K\setminus S$ is isolated in $F_0$ and has no
neighbor in $L'$. This proves (i).

We now prove (ii). Fix $B\subseteq K$ and let $U=L\setminus N_F(B)$.
If $B=\emptyset$, then $U=L$, and the vertices of $L'$ are
isolated in $F[L\cup V(D)]$. By \eqref{eq:model-f0} with
$B=\emptyset$ and the definition of $q$, we have
\begin{align*}
    |U|-\nu(F[U\cup V(D)])
    &=|L_0|-\nu(F_0[L_0\cup V(D)])+q\\
    &=\max_{Y\subseteq V(D)}
        \bigl(w(D-Y;\{z\},R\setminus\{z\})-|Y|\bigr)+q\\
    &=\max_{Y\subseteq V(D)}
        \bigl(w(D-Y;\emptyset,R)-|Y|\bigr).
\end{align*}
This proves \eqref{eq:deficiency} for $B=\emptyset$.

Suppose $B\ne\emptyset$. Let $B_S=B\cap S$ and
$H=G[V(D)\cup B_S]$. By (i), $U=L\setminus N_F(B_S)$.
For each $Y\subseteq V(D)$, the components of
$G[V(D)\cup B]-Y$ disjoint from $B$ and the components of
$H-Y$ disjoint from $B_S$ are precisely the components of
$D-Y$ with no neighbor in $B_S$. Hence
$
w(G[V(D)\cup B]-Y;B,R)=w(H-Y;B_S,R).
$
If $B_S=\emptyset$, then $U=L$ and $H=D$. Thus
\eqref{eq:deficiency} follows from the case $B=\emptyset$.
Suppose $B_S\ne\emptyset$. Every vertex of $L'$ has a
neighbor in $B_S$. Thus, for $U_0=L_0\setminus N_{F_0}(B_S)$,
we have $U=U_0$ and $F[U\cup V(D)]=F_0[U_0\cup V(D)]$.
For each $Y\subseteq V(D)$, either $z\in Y$ or $z$ has a
neighbor in $B_S$ in $H-Y$, since $z$ is adjacent to every
vertex of $S$. By the equality condition in
Lemma \ref{lem:weight-boundary} for $H$, with $(B,X)$ replaced by
$(B_S,Y)$, we have
$
w(H-Y;B_S\cup\{z\},R\setminus\{z\})=w(H-Y;B_S,R).
$
Applying \eqref{eq:model-f0} to $B_S$ gives
\eqref{eq:deficiency}. This completes the induction for (i) and (ii).

    We next prove (iii).

    \begin{claim}\label{claim:model-admissibility}
        For every $B\subseteq K$, we have
        $$
        |L|-\nu(F[L\cup V(D)\cup B])
        =\max_{X\subseteq V(D)\cup B}
        \left(w(G[V(D)\cup B]-X;B,R)-|X|\right).
        $$
    \end{claim}

   \begin{proof}[Proof of Claim \ref{claim:model-admissibility}]
    Fix $B\subseteq K$. By \eqref{eq:component-hall} for $F$ with
    $(X,Y)$ replaced by $(\emptyset,V(D)\cup B)$, we have
    \begin{equation}\label{eq:model-admissibility-hall}
        |L|-\nu(F[L\cup V(D)\cup B])
        =\max_{X\subseteq V(D)\cup B}
        \left(|L\setminus N_F((V(D)\cup B)\setminus X)|-|X|\right).
    \end{equation}
  For every $X\subseteq V(D)\cup B$, there are unique sets
$Y\subseteq V(D)$ and $B'\subseteq B$ such that
$X=Y\cup(B\setminus B')$. Thus
$(V(D)\cup B)\setminus X=(V(D)\setminus Y)\cup B'$ and
$|X|=|Y|+|B\setminus B'|$.

    Fix $B'\subseteq B$ and let $U'=L\setminus N_F(B')$.
    By \eqref{eq:component-hall} for $F$ with $(X,Y)$ replaced by
    $(B',V(D))$, and by (ii) for $B'$, we have
    \begin{align}
        &\max_{Y\subseteq V(D)}
        \left(|L\setminus N_F((V(D)\setminus Y)\cup B')|-|Y|\right)
        -|B\setminus B'| \notag\\
        &\qquad=|U'|-\nu(F[U'\cup V(D)])-|B\setminus B'| \notag\\
        &\qquad=\max_{Y\subseteq V(D)}
        \left(w(G[V(D)\cup B']-Y;B',R)-|Y|\right)-|B\setminus B'|.
        \label{eq:model-admissibility-fixed-boundary}
    \end{align}
    Since $X=Y\cup(B\setminus B')$, we have
    $G[V(D)\cup B]-X=G[V(D)\cup B']-Y$, and the vertices of $B$
    remaining in this graph are exactly those of $B'$. Hence
    \begin{equation}\label{eq:model-admissibility-weight}
        w(G[V(D)\cup B]-X;B,R)-|X|
        =w(G[V(D)\cup B']-Y;B',R)-|Y|-|B\setminus B'|.
    \end{equation}
    Taking the maximum of both sides of
    \eqref{eq:model-admissibility-fixed-boundary} for $B'\subseteq B$
    and using \eqref{eq:model-admissibility-hall} and
    \eqref{eq:model-admissibility-weight} proves the claim.
\end{proof}

    Fix $B\subseteq K$. By Claim \ref{claim:model-admissibility},
    $G[V(D)\cup B]$ is $(B,R)$-admissible if and only if
    $|L|-\nu(F[L\cup V(D)\cup B])\le 0$. Since
    $\nu(F[L\cup V(D)\cup B])\le |L|$, it follows that $G[V(D)\cup B]$ is $(B,R)$-admissible if and only if
    $F[L\cup V(D)\cup B]$ has a matching saturating $L$. This completes the proof.
\end{proof}

We obtain an allocation from a matching saturating the left of the
union of the bipartite graphs given by Lemma \ref{lem:model}.

\begin{lemma}\label{lem:allocation}
	Let $G$ be a $(B,R)$-admissible chordal graph, where $B$ is a nonempty
	clique and $R\subseteq V(G)\setminus B$ has size at most one.
	Let $K$ be a clique containing $B$ and disjoint from $R$, and let
	$D_1,\dots,D_m$ be the components of $G-K$. Then there is an
	allocation $(B_0,B_1,\dots,B_m)$ at $K$ for $R$ with
	$B_i\subseteq N_G(V(D_i))$ for $1\le i\le m$.
\end{lemma}

\begin{proof}
	For each $i$, let $G_i=G[V(D_i)\cup K]$ and $R_i=R\cap V(D_i)$.
	Apply Lemma \ref{lem:model} to $G_i$ with clique $K$, component
	$D_i$ and root set $R_i$ to obtain a bipartite graph $F_i$ with
	bipartition $(L_i,V(D_i)\cup K)$. Choose $L_1,\dots,L_m$
	pairwise disjoint and disjoint from $V(G)$. Let
	$L=\bigcup_{i=1}^m L_i$. Define $F$ to be the bipartite graph
	with bipartition $(L,V(G))$ and edge set
	$E(F)=\bigcup_{i=1}^m E(F_i)$.

	\begin{claim}\label{claim1}
		For every $W\subseteq V(G)$, the following hold.
		\begin{lst}
			\item[(i)] $|L\setminus N_F(V(G)\setminus W)|\le |W|$.
			\item[(ii)] If $B\subseteq W\cap K$ and $K\setminus W\ne\emptyset$,
			then $|L\setminus N_F(V(G)\setminus W)|$ is at most $|W|-1$
			when $R\ne\emptyset$ and at most $|W|-2$ when $R=\emptyset$.
		\end{lst}
	\end{claim}

	\begin{proof}[Proof of Claim \ref{claim1}]
		Fix $W\subseteq V(G)$ and let $Q=W\cap K$. For each $i$,
		let $U_i=L_i\setminus N_{F_i}(K\setminus Q)$.
		By \eqref{eq:component-hall} for $F_i$ with $(X,Y)$ replaced
		by $(K\setminus Q,V(D_i))$, we have
		\begin{equation}\label{eq:allocation-hall}
		    |U_i|-\nu(F_i[U_i\cup V(D_i)])
		    =\max_{S\subseteq V(D_i)}
		    \left(|L_i\setminus N_{F_i}((V(D_i)\setminus S)\cup(K\setminus Q))|-|S|\right).
		\end{equation}
		By Lemma \ref{lem:model}(ii) for $F_i$, since 
		$G[V(D_i)\cup(K\setminus Q)]-Y_i=G_i-(Y_i\cup Q)$
		for each $Y_i\subseteq V(D_i)$, we have
		\begin{equation}\label{eq:allocation-weight}
		    \begin{aligned}
		        |U_i|-\nu(F_i[U_i\cup V(D_i)])
		        &=\max_{Y_i\subseteq V(D_i)}
		        \left(w(G[V(D_i)\cup(K\setminus Q)]-Y_i;K\setminus Q,R_i)-|Y_i|\right)\\
		        &=\max_{Y_i\subseteq V(D_i)}
		        \left(w(G_i-(Y_i\cup Q);K\setminus Q,R_i)-|Y_i|\right).
		    \end{aligned}
		\end{equation}

		Let $Z_i=W\cap V(D_i)$ for each $i$. By the construction of $F$,
		$N_F(L_i)=N_{F_i}(L_i)$. The intersection of
		$V(G)\setminus W$ with the right of $F_i$ is
		$(V(D_i)\setminus Z_i)\cup(K\setminus Q)$. Thus
		$$
		L_i\setminus N_F(V(G)\setminus W)
		=L_i\setminus N_{F_i}((V(D_i)\setminus Z_i)\cup(K\setminus Q)).
		$$
		Taking $S=Z_i$ in \eqref{eq:allocation-hall} gives
		\begin{equation}\label{eq:allocation-local}
		    |L_i\setminus N_F(V(G)\setminus W)|-|Z_i|
		    \le |U_i|-\nu(F_i[U_i\cup V(D_i)]).
		\end{equation}
		Since the sets $L_1,\dots,L_m$ partition $L$ and
		$|W|=|Q|+\sum_{i=1}^m |Z_i|$, summing
		\eqref{eq:allocation-local} over $1\le i\le m$ and
		subtracting $|Q|$ gives
		\begin{equation}\label{eq:allocation-total}
		    |L\setminus N_F(V(G)\setminus W)|-|W|
		    \le \sum_{i=1}^m \left(|U_i|-\nu(F_i[U_i\cup V(D_i)])\right)-|Q|.
		\end{equation}

		For each $i$, choose $Y_i\subseteq V(D_i)$ attaining the maximum
		in \eqref{eq:allocation-weight}. Let $X=Q\cup\bigcup_{i=1}^m Y_i$.
		Since $D_1,\dots,D_m$ are the components of $G-K$ and
$X\cap K=Q$, for $1\le i\le m$, we have
$
N_{G-X}(V(D_i)\setminus Y_i)\subseteq K\setminus Q.
$
Thus the components of $G-X$ disjoint from $K$ are precisely the
components disjoint from $K\setminus Q$ in the graphs
$G_i-(Y_i\cup Q)$. Each such component $C$ lies in a unique
$D_i-Y_i$ and satisfies $V(C)\cap R=V(C)\cap R_i$. Thus,
		$$
		w(G-X;K,R)=\sum_{i=1}^m w(G_i-(Y_i\cup Q);K\setminus Q,R_i).
		$$
		By \eqref{eq:allocation-weight} and
		$|X|=|Q|+\sum_{i=1}^m|Y_i|$, the right side of
		\eqref{eq:allocation-total} equals $w(G-X;K,R)-|X|$.
		Since $B\subseteq K$, we have $w(G-X;K,R)\le w(G-X;B,R)$.
		By the $(B,R)$-admissibility of $G$, we obtain
		$$
		|L\setminus N_F(V(G)\setminus W)|-|W|
		\le w(G-X;K,R)-|X|\le w(G-X;B,R)-|X|\le 0,
		$$
		which proves (i).

		We next show (ii). Now $B\subseteq Q$ and
		$K\setminus Q\ne\emptyset$. Since $X\cap K=Q$, the clique
		$K\setminus Q$ lies in a component $C$ of $G-X$. Since $B\subseteq X$,
		we have $w(C;B,R)=2-|V(C)\cap R|\ge 2-|R|$ and $w(C;K,R)=0$.
		For every other component $C'$ of $G-X$, we have
		$w(C';K,R)\le w(C';B,R)$. Therefore,
		$$
		w(G-X;K,R)-|X|
		\le w(G-X;B,R)-|X|-(2-|R|)
		\le -2+|R|.
		$$
		Combining this with \eqref{eq:allocation-total} gives
		$|L\setminus N_F(V(G)\setminus W)|\le |W|-2+|R|$,
		which proves (ii).
	\end{proof}

	Fix $U\subseteq L$ and let $W=N_F(U)$. Then
	$U\subseteq L\setminus N_F(V(G)\setminus W)$, and
	Claim \ref{claim1}(i) gives $|U|\le |N_F(U)|$. By
	Lemma \ref{lem:hall}, $F$ has a matching saturating $L$.

	Let $M$ be any matching of $F$ saturating $L$. For $1\le i\le m$,
	let $B_i$ consist of the vertices of $K$ matched to $L_i$, and let
	$B_0$ consist of the unmatched vertices of $K$. Hence the sets
	$B_0,\dots,B_m$ partition $K$. For each $i$, the edges of $M$
	incident with $L_i$ form a matching of $F_i[L_i\cup V(D_i)\cup B_i]$
	saturating $L_i$. By Lemma \ref{lem:model}(iii),
	$G[V(D_i)\cup B_i]$ is $(B_i,R_i)$-admissible. By
	Lemma \ref{lem:model}(i), every vertex of
	$K\setminus N_G(V(D_i))$ is isolated in $F_i$, and hence
	$B_i\subseteq N_G(V(D_i))$. Thus $(B_0,\dots,B_m)$ is the
	required allocation. This completes the proof.
\end{proof}

Let $F$ be the bipartite graph constructed in the proof of
Lemma \ref{lem:allocation}. Each matching $M$ of $F$ saturating
$L$ induces an allocation $(B_0(M),\dots,B_m(M))$ at $K$ for
$R$, where $B_i(M)$ consists of the vertices of $K$ matched
to $L_i$ for $1\le i\le m$, and $B_0(M)$ consists of the
unmatched vertices of $K$. Conversely, an allocation $(B_0,\dots,B_m)$
at $K$ for $R$ also gives a matching in the same graph $F$.
By Lemma \ref{lem:model}(iii), each $F_i$ has a matching
from $L_i$ into $V(D_i)\cup B_i$. Since these matchings use
pairwise disjoint vertex sets $L_i\cup V(D_i)\cup B_i$,
their union is a matching $M$ of $F$ saturating $L$.
By construction, $B_i(M)\subseteq B_i$ for each $1\le i\le m$.

In a directed graph $H$, let $\overrightarrow{xy}$ denote a
directed edge from $x$ to $y$. The \emph{indegree} and
\emph{outdegree} of $x$ are the numbers of directed edges
entering and leaving $x$, respectively. We use $\overrightarrow{P}$
and $\overrightarrow{C}$ for a directed path and a directed
cycle, respectively. For a vertex $a$ on such a path or cycle,
let $a^-$ and $a^+$ denote its predecessor and successor along
the path or cycle, respectively, when they exist. For vertices
$u,v$ of a directed cycle $\overrightarrow{C}$, let
$u\overrightarrow{C}v$ denote the directed path along the cycle
from $u$ to $v$, consisting only of $u$ if $u=v$. A vertex $y$
is \emph{reachable} from $x$ if $H$ has a directed $(x,y)$-path,
possibly of length zero.

\begin{lemma}\label{lem:fixed}
	Let $G$ be an $(A,\emptyset)$-admissible chordal graph, where $A$
	is a clique of size at least two, and let $K$ be a clique containing
	$A$. If no allocation at $K$ separates $A$, then there is a
	component of $G-K$ to which every allocation at $K$ assigns
	all vertices of $A$.
\end{lemma}

\begin{proof}
	Let $D_1,\dots,D_m$ be the components of $G-K$, and let $F$
	be the bipartite graph with bipartition $(L,V(G))$ constructed in the proof of
	Lemma \ref{lem:allocation} with $B=A$ and $R=\emptyset$.
	By Lemma \ref{lem:allocation}, there is an allocation at $K$. Since $|A|\ge2$
	and no allocation at $K$ separates $A$, every allocation at
	$K$ assigns all of $A$ to one component of $G-K$. Suppose
	that two allocations $(B_0,\dots,B_m)$ and $(B'_0,\dots,B'_m)$
	satisfy $A\subseteq B_i$ and $A\subseteq B'_j$ for distinct
	$i,j\ge1$.

	\begin{claim}\label{claim:fixed-saturating-A}
		Every matching of $F$ saturating $L$ also saturates $A$.
	\end{claim}

	\begin{proof}[Proof of Claim \ref{claim:fixed-saturating-A}]
		If such a matching $N$ leaves a vertex $a\in A$ unmatched,
		then $a\in B_0(N)$ and $G[\{a\}]$ is a singleton part of
		the allocation induced by $N$. Since $|A|\ge2$, this
		allocation separates $A$, which contradicts the hypothesis.
	\end{proof}

	Recall that the two allocations give matchings $M$ and $M'$
	of $F$ saturating $L$, with $B_t(M)\subseteq B_t$ and
	$B_t(M')\subseteq B'_t$ for each $1\le t\le m$. By
	Claim \ref{claim:fixed-saturating-A}, both matchings saturate
	$A$. Since $A\subseteq B_i$ and the sets $B_0,\dots, B_m$ partition $K$, it follows that $A\subseteq B_i(M)$. Similarly,
	$A\subseteq B_j(M')$.

	For each vertex $x\in V(G)$ matched by $M$, let $\ell(x)$ be
	its partner in $M$. Define the digraph $H$ on $V(G)$ by taking
	$\overrightarrow{xy}$ as a directed edge of $H$ if and only if
	$x$ is matched by $M$, $x\ne y$, and $\ell(x)y\in E(F)$. 

We introduce two matching exchanges in $H$, see
Figure \ref{fig:matching-exchanges}. Let
$\overrightarrow{P}=x_0x_1\cdots x_s$ be a directed path in $H$
with $s\ge1$ and $x_s$ unmatched by $M$, or let
$\overrightarrow{C}=x_0x_1\cdots x_{s-1}x_0$ be a directed cycle
in $H$ with $s\ge2$. In the cycle case, let $x_s=x_0$.
For each $0\le t<s$, we have $\overrightarrow{x_tx_{t+1}}\in E(H)$.
By the definition of $H$, we have $\ell(x_t)x_t\in M$ and
$\ell(x_t)x_{t+1}\in E(F)$. Let
$$
M_1=(M\setminus\{\ell(x_t)x_t\mid 0\le t<s\})
\cup\{\ell(x_t)x_{t+1}\mid 0\le t<s\}.
$$
In both cases, $M_1$ is a matching of $F$ saturating $L$.
We call this operation a \emph{matching exchange on a path}
or a \emph{matching exchange on a cycle}, respectively.

A path exchange leaves $x_0$ unmatched and matches each $x_t$
to $\ell(x_{t-1})$ for $1\le t\le s$, including the previously
unmatched vertex $x_s$. A cycle exchange preserves the set of
matched vertices in $V(G)$ and matches each vertex $x$ of
$\overrightarrow{C}$ to $\ell(x^-)$, where $x^-$ is its
predecessor on $\overrightarrow{C}$.

\begin{figure}[!t]
	\centering
	\includegraphics[width=.95\linewidth]{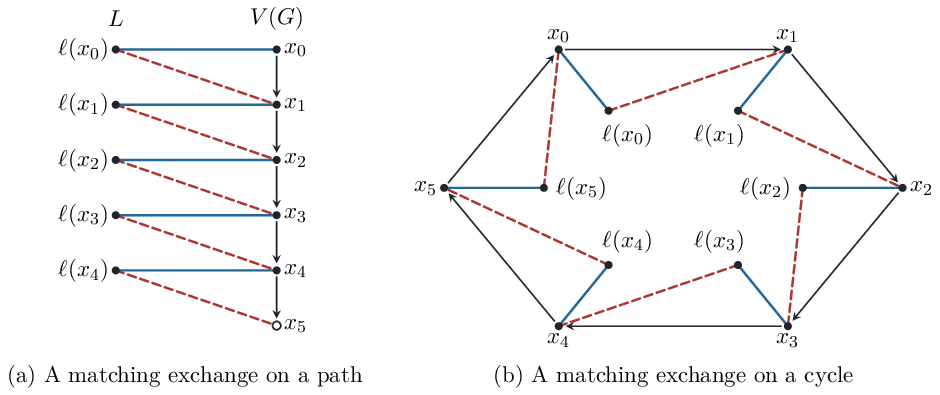}
	\caption{Two matching exchanges in $H$. 
The solid blue edges are removed from $M$ and
the dashed red edges are added.}
	\label{fig:matching-exchanges}
\end{figure}

	\begin{claim}\label{claim:fixed-reachable-matched}
		Every vertex reachable in $H$ from a vertex of $A$ is
		matched by $M$.
	\end{claim}

	\begin{proof}[Proof of Claim \ref{claim:fixed-reachable-matched}]
		Suppose that some $y$ unmatched by $M$ is reachable from
		$a\in A$. Since $a$ is matched by $M$, a directed
		$(a,y)$-path has positive length. A path exchange along
		this path gives a matching saturating $L$ that leaves $a$
		unmatched, which contradicts
		Claim \ref{claim:fixed-saturating-A}.
	\end{proof}

	\begin{claim}\label{claim:fixed-cycle}
		There is a directed cycle $\overrightarrow{C}$ in $H$
		containing $A$ such that $\ell(a^-)\in L_j$ for every
		$a\in A$, where $a^-$ is the predecessor of $a$ on
		$\overrightarrow{C}$.
	\end{claim}

	\begin{proof}[Proof of Claim \ref{claim:fixed-cycle}]
		Let $H'$ be the subdigraph of $H$ with vertex set $V(G)$
		and edge set
		$$
		E(H')=\{\overrightarrow{xy}\in E(H)\mid y\ell(x)\in M'\}.
		$$
		For each $u\in L$, let $x$ and $y$ be its partners in $M$
		and $M'$, respectively. If $x=y$, then $ux\in M\cap M'$.
		If $x\ne y$, the two edges $ux$ and $uy$ of
		$M\triangle M'$ give the directed edge
		$\overrightarrow{xy}\in E(H')$. Since $M\ne M'$, the digraph $H'$ has an edge.

		We assert that every vertex of $H'$ has indegree and
		outdegree at most one. To the contrary, suppose that $H'$ contains two distinct directed edges
		$\overrightarrow{xy}$ and $\overrightarrow{xy'}$. By the definition of $H'$, $y\ell(x)$ and $y'\ell(x)\in M'$, which contradicts
		that $M'$ is a matching. 
        Suppose that $H'$ contains two distinct directed edges
		$\overrightarrow{xy}$ and $\overrightarrow{x'y}$. Similarly,  $y\ell(x)$ and $y\ell(x')\in M'$ and hence
		$\ell(x)=\ell(x')$. Thus, matching $M$ contains two edges $x\ell(x)$ and
		$x'\ell(x')$, which
		contradicts that $M$ is a matching. 
		Thus the directed edges of $H'$ form vertex-disjoint
		directed paths and cycles.

		Let $\overrightarrow{P'}$ be one of these paths, with last
		directed edge $\overrightarrow{xy}$. By the definition of
		$H'$, $y\ell(x)\in M'$. Suppose that $y$ is matched by
		$M$. Since $x\ne y$ and $M$ is a matching,
		$\ell(y)\ne\ell(x)$. Since $M'$ saturates $L$, the vertex
		$\ell(y)$ has a partner $z$ in $M'$. As $y\ell(x)\in M'$,
		we have $z\ne y$ and $\overrightarrow{yz}\in E(H')$,
		which contradicts that $y$ has outdegree zero in $H'$.
		Thus $y$ is unmatched by $M$. By
		Claim \ref{claim:fixed-reachable-matched},
		$V(\overrightarrow{P'})\cap A=\emptyset$.

		For each $a\in A$, its partners in $M$ and $M'$ belong
		to the disjoint sets $L_i$ and $L_j$, respectively. Hence
		$M'$ matches $\ell(a)$ to a vertex different from $a$,
		giving a directed edge of $H'$ leaving $a$. Since none
		of the path components contains $a$, it lies on a
		directed cycle of $H'$.

		Choose such a cycle $\overrightarrow{C}$ with
		$V(\overrightarrow{C})\cap A\ne\emptyset$. For each
		$\overrightarrow{xy}\in E(\overrightarrow{C})$, replace
		$x\ell(x)$ in $M$ with $y\ell(x)$. Let $M_{\overrightarrow{C}}$
		consist of the new edges and the edges of $M$ incident
		with $V(G)\setminus V(\overrightarrow{C})$. By the cycle
		exchange, $M_{\overrightarrow{C}}$ is a matching of $F$
		saturating $L$. By the definition of $H'$, the new edges
		match the vertices of $\overrightarrow{C}$ to their
		partners in $M'$. Thus the allocation induced by
		$M_{\overrightarrow{C}}$ assigns $A\cap V(\overrightarrow{C})$
		to $D_j$ and $A\setminus V(\overrightarrow{C})$ to $D_i$.
		If $A\setminus V(\overrightarrow{C})\ne\emptyset$, this
		allocation separates $A$, which contradicts the hypothesis.
		Thus $A\subseteq V(\overrightarrow{C})$. For every $a\in A$,
		we have $a\ell(a^-)\in M'$ by the definition of $H'$.
		Since $a\in B_j(M')$, we have $\ell(a^-)\in L_j$.
	\end{proof}

	\begin{claim}\label{claim:fixed-reachability}
		Let $v\in A$ and $a\in A\setminus\{v\}$. If every vertex of
		$A\setminus\{v\}$ is reachable from $a$ in $H-v$, then
		every vertex of $K\setminus\{v\}$ is reachable from $a$
		in $H-v$.
	\end{claim}

	\begin{proof}[Proof of Claim \ref{claim:fixed-reachability}]
		Let $W$ consist of $v$ and all vertices reachable from $a$
		in $H-v$. Now $A\subseteq W\cap K$. Fix
		$w\in W\setminus\{v\}$. By
		Claim \ref{claim:fixed-reachable-matched}, $w$ is matched
		by $M$. If $y\in N_F(\ell(w))\setminus W$, then
		$\overrightarrow{wy}\in E(H-v)$ and $y$ is reachable
		from $a$ in $H-v$, which contradicts $y\notin W$. Thus, $N_F(\ell(w))\setminus W=\emptyset$. This implies that $L\setminus N_F(V(G)\setminus W)$ contains the
		$|W|-1$ distinct partners of the vertices of
		$W\setminus\{v\}$, that is, $|W|-1\le |L\setminus N_F(V(G)\setminus W)|$. 

		If $K\setminus W\ne\emptyset$, by
		Claim \ref{claim1}(ii) with $B=A$ and $R=\emptyset$, we have that
		$$
		|W|-1\le |L\setminus N_F(V(G)\setminus W)|\le |W|-2,
		$$
		a contradiction. Thus $K\subseteq W$, which proves the claim.
	\end{proof}

	Fix $v\in A$, and let $a$ be the first vertex of
	$A\setminus\{v\}$ along $\overrightarrow{C}$ from $v$.
	Let $a^-$ be its predecessor on $\overrightarrow{C}$.
	By Claim \ref{claim:fixed-cycle}, $\ell(a^-)\in L_j$.
	Since $\ell(v)\in L_i$, we have $a^-\ne v$.

	Let $x$ be the first vertex of $v\overrightarrow{C}a^-$
	with $\ell(x)\notin L_i$. Its predecessor $x^-$ on
	$\overrightarrow{C}$ satisfies $\ell(x^-)\in L_i$. The
	directed edge $\overrightarrow{x^-x}$ gives
	$\ell(x^-)x\in E(F_i)$, and hence $x\in V(D_i)\cup K$.
	Every vertex of $D_i$ matched by $M$ has its partner in
	$L_i$. Since $\ell(x)\notin L_i$ and $\ell(v)\in L_i$,
	we have $x\in K\setminus\{v\}$.

	Since $(a\overrightarrow{C}v)-v$ contains $A\setminus\{v\}$,
	Claim \ref{claim:fixed-reachability} gives a directed
	$(a,x)$-path $\overrightarrow{P}$ in $H-v$. We obtain a
	directed $(a,a^-)$-walk in $H-v$ by following $\overrightarrow{P}$
	and then $x\overrightarrow{C}a^-$. A directed $(a,a^-)$-path
	in this walk, together with $\overrightarrow{a^-a}$, forms
	a directed cycle $\overrightarrow{C'}$ in $H-v$.

	For each $\overrightarrow{xy}\in E(\overrightarrow{C'})$,
	replace $x\ell(x)$ in $M$ with $y\ell(x)$. Let
	$M_{\overrightarrow{C'}}$ consist of the new edges and the
	edges of $M$ incident with $V(G)\setminus V(\overrightarrow{C'})$.
	By the cycle exchange, $M_{\overrightarrow{C'}}$ is a
	matching of $F$ saturating $L$. Since $\overrightarrow{C'}$
	contains $\overrightarrow{a^-a}$ and avoids $v$,
	$M_{\overrightarrow{C'}}$ contains $a\ell(a^-)$ and
	$v\ell(v)$. Thus its induced allocation assigns $a$ to
	$D_j$ and $v$ to $D_i$, which contradicts the hypothesis.
\end{proof}

We now apply Lemma \ref{lem:fixed} to the blocks of a clique tree.
%We use Lemma \ref{lem:fixed} together with a clique tree to find
%a clique $K$ containing $A$ and an allocation at $K$ that separates $A$.

\begin{lemma}\label{lem:separate}
    Let $G$ be an $(A,\emptyset)$-admissible chordal graph, where
    $A$ is a clique of size at least two. Then there is a clique $K$
    containing $A$ and an allocation at $K$ separating $A$.
\end{lemma}

\begin{proof}
    Suppose that no clique containing $A$ admits an allocation
    separating $A$. By Lemma \ref{lem:fixed}, for each clique $Q$
    containing $A$, there is a component $D_Q$ of $G-Q$ to which
    every allocation at $Q$ assigns all of $A$.

    Since $G$ is $(A,\emptyset)$-admissible and $A$ is a nonempty clique, $G$ is connected.
    Let $T$ be a
    clique tree of $G$. By Lemma \ref{lem:clique-tree-properties},
    the blocks containing $A$ induce a nonempty subtree $F_A$
    of $T$.
    For each block $Q\in V(F_A)$, by Lemma \ref{lem:clique-tree-properties},  $T_{D_Q}$ is the nonempty subtree
    of $T$ induced by the blocks containing a vertex of $D_Q$. Since
    $Q\cap V(D_Q)=\emptyset$, we have $Q\notin V(T_{D_Q})$.
    
    Let $S_Q$ be the component of $T-\{Q\}$ containing $T_{D_Q}$. Since $T$ is a tree, $Q$ has a unique neighbor $Q^*$ in
$S_Q$, that is, $QQ^*\in E(T).$

    \begin{claim}\label{claim}
        There is an edge $KK'$ of $F_A$ with $K^*=K'$ and
        $(K')^*=K$.
    \end{claim}

    \begin{proof}[Proof of Claim \ref{claim}]
        Fix $Q\in V(F_A)$. By Lemma \ref{lem:allocation} with $B=A$
        and $R=\emptyset$, there is an allocation at $Q$ in which
        each assigned vertex has a neighbor in the component
        to which it is assigned. Since this allocation assigns
        all of $A$ to $D_Q$, each vertex of $A$ has a neighbor
        in $D_Q$.

        Fix $a\in A$. Let $\bar{a}\in N_G(a)\cap V(D_Q)$. Recall that every edge of $G$ belongs to a maximal clique.
        Let $\bar{Q}$ be a block of $T$ containing the edge
        $a\bar{a}$. Since $\bar{Q}\in V(T_{D_Q})$ and $S_Q$ is a component of $T-\{Q\}$ containing $T_{D_{Q}},$ we have that $\bar{Q}\in V(S_Q).$ Let $P$ be the unique $(Q,\bar{Q})$-path in $T$.
Since $\bar{Q}\in V(S_Q)$, $Q^*$ lies on $P$.
Since both $Q$ and $\bar{Q}$ belong to the subtree $F_a$,
$P$ belongs to the subtree $F_a$. Thus $a\in Q^*$.
        Since  $a\in A$ is arbitrary, $A\subseteq Q^*$ and hence $Q^*\in V(F_A)$.

        For each block $Q\in V(F_A)$, there is an edge $QQ^*$ of $F_A$. Since $|E(F_A)|=|V(F_A)|-1$, there exist two
        distinct blocks $K$ and $K'$ such that $K^*=K'$ and $(K')^*=K$.
    \end{proof}

    By Claim \ref{claim}, let $KK'$ be an edge with $K^*=K'$ and $(K')^*=K$. Let $T_1$ and $T_2$ be the two components of $T-KK'$
containing $K$ and $K'$, respectively.
    Since $K^*=K'$, we have that $T_2=S_K$.
    Similarly, $T_1=S_{K'}$.

    Let $J=K\cap K'$. 
    By
    Lemma \ref{lem:clique-separator} for $T_1$ and $T_2$,  let $W_1,W_2$ be the sets such that $W_1,W_2$ partition $V(G)\setminus J$ and
    $[W_1,W_2]=\emptyset$. In particular,
    $K\setminus J\subseteq W_1$ and $K'\setminus J\subseteq W_2$.
    Since $D_K$ is a component of $G-K$ and $J\subseteq K$,
we have $V(D_K)\cap J=\emptyset$. Each vertex of $D_K$
belongs to a block of $T_{D_K}\subseteq T_2$. Hence
$V(D_K)\subseteq W_2$. 

    Since $J$ is a clique containing $A$, by Lemma \ref{lem:allocation}, there is an allocation at $J$. Fix such an allocation at $J$. By Lemma \ref{lem:fixed}, all vertices of $A$ are assigned to a 
    component of $G-J$. Since $[W_1,W_2]=\emptyset$, this
    component lies in $G[W_1]$ or $G[W_2]$. By symmetry, we
    may assume that it lies in $G[W_1]$. Let $D_1,\dots,D_m$ be the
    components of $G-J$, where $D_1,\dots,D_s$ belong to $G[W_1]$
    and $D_{s+1},\dots,D_m$ belong to $G[W_2]$. Denote the allocation at $J$
    by $(B_0,\dots,B_m)$ and let
    $
        J_1=\bigcup_{t=1}^s B_t$ and $G'=G[W_1\cup J_1].
    $
    Then $A\subseteq J_1$.

    \begin{claim}\label{claim:separate-side-admissible}
         $G'$ is $(J_1,\emptyset)$-admissible.
    \end{claim}

    \begin{proof}[Proof of Claim \ref{claim:separate-side-admissible}]
        For $1\le t\le s$, let $G_t=G[V(D_t)\cup B_t]$. By the allocation at $J$, each $G_t$ is $(B_t,\emptyset)$-admissible  and the sets $V(G_1),\dots,V(G_s)$ partition
        $V(G')$. Let $H$ be their disjoint union. Then $H$ is a
        spanning subgraph of $G'$ and $J_1\cap V(G_t)=B_t$
        for each $t$.

        Fix $X\subseteq V(G')$ and let $X_t=X\cap V(G_t)$ for
        each $1\le t\le s$. 
        Since $H-X$ is a spanning subgraph of $G'-X$,  every
component of $G'-X$ is a union of components of $H-X$. Thus
$G'-X$ has at most as many components disjoint from $J_1$ as
$H-X$ does.
        Since each component disjoint
        from $J_1$ has weight two, we have
        $$
            w(G'-X;J_1,\emptyset)
            \le w(H-X;J_1,\emptyset)
            = \sum_{t=1}^s w(G_t-X_t;B_t,\emptyset)
            \le \sum_{t=1}^s |X_t|
            = |X|,
        $$
        which implies that $G'$ is $(J_1,\emptyset)$-admissible.
    \end{proof}

    Let $K_1=K\cap V(G')=(K\setminus J)\cup J_1$.
    Since $A \subseteq J_1 \subseteq K_1 \subseteq K$,
$J_1$ is a nonempty clique and $K_1$ is a clique containing $J_1$.
By Claim \ref{claim:separate-side-admissible}, $G'$ is a $(J_1,\emptyset)$-admissible chordal graph.
By Lemma \ref{lem:allocation} for $G'$ with boundary $J_1$, there is an allocation at $K_1$.
    Since $J\subseteq K\subseteq W_1\cup J$ and
    $[W_1,W_2]=\emptyset$, the graph $G-K$ is the disjoint
    union of $G[W_1\setminus K]=G'-K_1$ and $G[W_2]$. Its
    components are those of $G'-K_1$ and $D_{s+1},\dots,D_m$.
    For each component $D$ of $G'-K_1$, let $B_D^*$ be the
    set assigned to $D$ by the allocation at $K_1$.
    For $s<t\le m$, let $B_{D_t}^*=B_t$. The former sets
    are pairwise disjoint subsets of $K_1$, and the latter are
    pairwise disjoint subsets of $J\setminus J_1$. Since
    $K_1\cap(J\setminus J_1)=\emptyset$, all the assigned sets
    are pairwise disjoint subsets of $K$.

    For each component $D$ of $G'-K_1$, the graph
    $G[V(D)\cup B_D^*]=G'[V(D)\cup B_D^*]$ is
    $(B_D^*,\emptyset)$-admissible by the allocation at $K_1$.
    For $D=D_t$ with $s<t\le m$, the same property follows
    from the allocation at $J$. Let $B_0^*$ consist of the remaining vertices of $K$. Now we obtain an allocation  at $K$.
By hypothesis, every allocation at $K$ assigns all vertices
of $A$ to $D_K$. However, since $A\subseteq J_1$ and
$V(D_K)\subseteq W_2$, the newly constructed allocation
at $K$ assigns no vertex of $A$ to $D_K$, a contradiction. This completes the proof.
\end{proof}

\begin{proof}[\bf{Proof of Theorem \ref{thm:rooted}}]
	We use induction on $n=|V(G)|$, where $n\ge |B|+|R|\ge2$.
	Since $G$ is $(B,R)$-admissible and $B$ is a nonempty clique, 
	$G$ is connected. If $n=2$, the  edge of $G$ is the
	required Hamilton path in both cases. Suppose $n\ge3$ and
	that both cases hold for graphs of smaller order.

	\begin{claim}\label{claim:allocation-hamilton-path}
		Let $K$ be a clique of $G$ disjoint from $R$, and let
		$a\in K\cup R$ and $b\in K$ with $R\subseteq\{a\}$.
		If $a$ and $b$ lie in different parts of some allocation
		at $K$ for $R$, then $G$ has a Hamilton $(a,b)$-path.
	\end{claim}

	\begin{proof}[Proof of Claim \ref{claim:allocation-hamilton-path}]
    If $K=V(G)$, then $G$ is complete and hence has
a Hamilton $(a,b)$-path.
    Let $D_1,\dots,D_m$ be the components of $G-K$. Let $(B_0,\dots,B_m)$ be an
    allocation  at $K$ for $R$ in which
    $a$ and $b$ lie in different parts.  For $1\le i\le m$, let
    $G_i=G[V(D_i)\cup B_i]$ and $R_i=R\cap V(D_i)$. Thus, $R_i\subseteq V(G_i)\setminus B_i.$
    Now $G_i$
    is a $(B_i,R_i)$-admissible chordal graph, and $B_i$ is a clique.
    Since $D_i$ is connected and contains $R_i$,
  by the $(B_i,R_i)$-admissibility of $G_i$, it follows that
    $|B_i|\ge w(G_i-B_i;B_i,R_i)=2-|R_i|.$
    Since $G_i$ contains at most one of $a$ and $b$, we have
    $|V(G_i)|<n$. By induction, for each $1\le i\le m$,  $G_i$ satisfies (i) and (ii).
    Without loss of generality, we suppose $a\in V(G_1)$  whenever $a\notin B_0$ and 
    $b\in V(G_m)$ whenever $b\notin B_0$. If not, we can relabel the components and their assigned sets.

    Next, we find Hamilton paths in each part.
    Fix $i\in\{1,\dots,m\}$.
    If $R_i=\{r\}$, by (ii), there is a Hamilton path in $G_i$
    with endpoints $r=a$ and $y\in B_i$.
    If $R_i=\emptyset$, let $x=a$ when $i=1$ and $a\notin B_0$,
    let $x=b$ when $i=m$ and $b\notin B_0$, and let $x$ be any
    vertex of $B_i$ otherwise. Since $x\in B_i$, by (i), there is a Hamilton $(x,y)$-path
in $G_i$ for some $y\in B_i\setminus\{x\}$. For each $v\in B_0$, let $\{v\}$ be a single-vertex path.

    Note that these paths are pairwise vertex-disjoint and cover
    $V(G)$. By construction, the path in the part containing $a$
    has endpoint $a$, and the path in the part containing $b$ has
    endpoint $b$. Since these parts are distinct, we can order
    and traverse the paths $P_1,\dots,P_t$ with $P_1$ starting
    at $a$ and $P_t$ ending at $b$. Let $x_j$ and $y_j$ be the
    first and last vertices of $P_j$, respectively. 
    Since among the path endpoints only $x_1$ may lie outside $K$, for $1\le j<t$,
the distinct vertices $y_j$ and $x_{j+1}$ belong to
the clique $K$, and hence $y_jx_{j+1}\in E(G)$. Joining the paths
    along these edges gives the Hamilton $(a,b)$-path
    $
        x_1P_1y_1\,x_2P_2y_2\,\cdots\,x_tP_ty_t.
    $
\end{proof}

We first show (i). Now $R=\emptyset$.
Fix $a\in B$. Since $|B|\ge2$, by Lemma \ref{lem:separate} with
$A=B$, there is a clique $K$ containing $B$ and an allocation at
$K$ separating $B$. Let $b$ be a vertex of $B$ in a different
part from $a$. By Claim \ref{claim:allocation-hamilton-path},
$G$ has a Hamilton $(a,b)$-path, which proves (i).

Next we show (ii). Now $R=\{r\}$. Suppose $r$ is adjacent to all vertices of $B.$ Let $A=B\cup\{r\}$. Since $r$ is adjacent to every vertex
of the clique $B$, the set $A$ is a clique.
For every $X\subseteq V(G)$, by Lemma \ref{lem:weight-boundary}
with $z=r$, we have
$  w(G-X;A,\emptyset)\le w(G-X;B,R)\le |X|.$
Thus $G$ is $(A,\emptyset)$-admissible. Since $|A|\ge 2$, applying (i) with boundary $A$ and prescribed
endpoint $r$ gives a Hamilton $(r,b)$-path for some
$b\in A\setminus\{r\}=B$.

Suppose $r$ has a nonneighbor in $B$. Let $T$ be a clique tree
of $G$. By Lemma \ref{lem:clique-tree-properties}, $F_B$ and
$F_r$ are nonempty subtrees of $T$. Since $B\cup\{r\}$ is not
a clique, $F_B$ and $F_r$ are disjoint. Let $P$ be a shortest
path in $T$ from $F_B$ to $F_r$, and let $KK'$ be its first edge,
with $K\in V(F_B)$. Thus $B\subseteq K$ and $r\notin K$.
Since $P$ is shortest, $K'\notin V(F_B)$. Choose
$b\in B\setminus K'$.
Let $J=K\cap K'$, and let $T_1,T_2$ be the components of
$T-KK'$ containing $K$ and $K'$, respectively. 

By Lemma \ref{lem:clique-separator}, there are two sets $W_1,W_2$ such that
$W_1,W_2$ partition $V(G)\setminus J$ and $[W_1,W_2]=\emptyset$.
Since $b\in K\setminus J$, we have $b\in W_1$. The last block
of $P$ belongs to $T_2$ and contains $r$. Since $r\notin J$,
we have $r\in W_2$.
Let $D_1,\dots,D_m$ be the components of $G-K$, with
$r\in V(D_1)$. Since $J\subseteq K$ and $[W_1,W_2]=\emptyset$,
each component of $G-K$ has its vertex set contained in exactly one
of $W_1$ and $W_2$.
Hence $V(D_1)\subseteq W_2$. Since $b\in W_1$, we have
$b\notin N_G(V(D_1))$.

By Lemma \ref{lem:allocation}, there is an allocation
$(B_0,\dots,B_m)$ at $K$ for $R$ with
$B_i\subseteq N_G(V(D_i))$ for $1\le i\le m$. The part
containing $r$ is $G[V(D_1)\cup B_1]$. Since $b\in K$ and
$b\notin N_G(V(D_1))$, we have $b\notin V(D_1)\cup B_1$.
Thus $r$ and $b$ lie in different parts of this allocation.
By Claim \ref{claim:allocation-hamilton-path} with $a=r$,
$G$ has a Hamilton $(r,b)$-path, which proves (ii). This completes the proof.
\end{proof}

\begin{proof}[\bf{Proof of Theorem \ref{thm:main}}]
	Let $G$ be a $2$-tough chordal graph of order at least three.
	Fix distinct vertices $u,v\in V(G)$ and let $B=\{v\}$ and
	$R=\{u\}$.

	Fix $X\subseteq V(G)$. We show that $G$ is $(B,R)$-admissible. If  $w(G-X;B,R)=0$, we are done, so assume that  $w(G-X;B,R)>0$. If $c(G-X)\ge2$, then each component of $G-X$ has weight
	at most two. By the $2$-toughness of $G$, we have
	$$
	w(G-X;B,R)\le 2c(G-X)\le |X|.
	$$

	If $c(G-X)=1$, let $C$ be the unique component of $G-X$.
	Since $w(C;B,R)>0$, we have $V(C)\cap B=\emptyset$ and hence
	$B\subseteq X$. Since $V(C)=V(G)\setminus X$ and $|R|=1$, we have
	$$
	w(G-X;B,R)=2-|V(C)\cap R|=1+|X\cap R|
	=|X\cap(B\cup R)|\le |X|.
	$$
	Thus $G$ is $(B,R)$-admissible.
	
	 Since $B$ is a clique of size
	$2-|R|=1$, by Theorem \ref{thm:rooted}(ii), there is a Hamilton
	$(u,v)$-path in $G$. Since $u$ and $v$ were arbitrary, $G$ is
	hamiltonian-connected.
\end{proof}

\section{Fractional hamiltonicity in tough graphs}\label{sec:fractional}

For a nonempty proper subset $S$ of $V(G)$, let $\partial_G(S)$
be the set of edges with exactly one endpoint in $S$. An edge
weighting $f:E(G)\to[0,1]$ is a \emph{fractional hamiltonian cycle} if
$$
\sum_{e\in E(G)} f(e)=|V(G)|
\quad\text{and}\quad
\sum_{e\in\partial_G(S)} f(e)\ge2
$$
for every nonempty proper subset $S$ of $V(G)$. A graph is
\emph{fractionally hamiltonian} if it admits such a weighting \cite{SU}.

\begin{conjecture}[Scheinerman and Ullman~{\cite{SU}}]\label{conj:fractional}
	Every $2$-tough graph of order at least three is fractionally hamiltonian.
\end{conjecture}

A graph $H$ is a \emph{supergraph} of $G$ if $V(G)\subseteq V(H)$
and $E(G)\subseteq E(H)$. If $V(H) = 
V(G)$, then $H$ is a spanning supergraph of $G$.

Wang's result permits us to apply Theorem \ref{thm:main} to a
chordal spanning supergraph.

\begin{lemma}[Wang~{\cite[Theorem~1]{W}}]\label{lem:wang}
	Let $G$ be a connected graph of order at least three. If $G$
	is not fractionally hamiltonian, then it has a chordal spanning
	supergraph with no Hamilton cycle.
\end{lemma}

\begin{proof}[\bf{Proof of Conjecture \ref{conj:fractional}}]
	Let $G$ be a $2$-tough graph of order at least three, and
	suppose to the contrary that $G$ is not fractionally hamiltonian. Since $G$
	is $2$-tough, it is connected. By Lemma \ref{lem:wang}, there
	is a chordal spanning supergraph $G'$ of $G$ with no Hamilton
	cycle.

	Fix $X\subseteq V(G')$ with $c(G'-X)\ge2$. Since $G-X$ is a
	spanning subgraph of $G'-X$, each component of $G'-X$ contains
	a component of $G-X$. Thus $c(G-X)\ge c(G'-X)\ge2$. By the
	$2$-toughness of $G$, we have
	$$
	|X|\ge 2c(G-X)\ge 2c(G'-X).
	$$
	Hence $G'$ is $2$-tough. Since $G'$ is chordal, by Theorem \ref{thm:main}, we have that $G'$
	is hamiltonian-connected.

	Choose an edge $uv$ of $G$ and a Hamilton $(u,v)$-path $P$
	in $G'$. Since $|V(G')|\ge3$, the path $P$ has at least two
	edges. Since $uv\in E(G')$, we obtain a Hamilton
	cycle by adding the edge $uv$ to $P$ in $G'$, a contradiction.
\end{proof}

\section*{\normalsize Declaration of AI use.}

Our initial attempts with ChatGPT 5.6 to improve the $10$-tough bound
of Kabela and Kaiser \cite{KK} were unsuccessful. With ChatGPT 6.2's
assistance, we modified Huang's subtree representation \cite{H26}
and lowered the toughness bound from $5$ to $4$.
Despite repeated attempts, ChatGPT 
6.2 was unable to improve the bound further on its own.

Then we shared with ChatGPT 6.2 some preliminary ideas from our recent work on Hamilton cycles, including partitioning a graph into subgraphs, using Hall's theorem
to find a matching that determines how to connect the parts, and
finding a Hamilton path in each subgraph by induction.
After many rounds of discussion with ChatGPT 6.2, we obtained a rough draft of the proof. We then rewrote the proof and independently verified all mathematical arguments. We take full responsibility for its content.

\section*{\normalsize Acknowledgement}
The authors thank Professor Xingzhi Zhan for his constant support and guidance.


\begin{thebibliography}{99}
		\setlength{\itemsep}{4pt}
		\setlength{\parsep}{0pt}
		\setlength{\parskip}{0pt}
\bibitem{AH}
R. Aharoni, P.E. Haxell, Hall's theorem for hypergraphs, J. Graph Theory 35 (2000), 83--88.

\bibitem{BBS02}
D. Bauer, H. Broersma, E. Schmeichel,
More progress on tough graphs -- the Y2K report,
Electron. Notes Discrete Math. 11 (2002), 63--80.

\bibitem{BBS}
D. Bauer, H. J. Broersma, E. Schmeichel,
Toughness in graphs -- a survey,
Graphs Combin. 22 (2006), 1--35.

\bibitem{BBV}
D. Bauer, H. J. Broersma, H. J. Veldman,
Not every 2-tough graph is Hamiltonian,
Discrete Appl. Math. 99 (2000), 317--321.

\bibitem{BP}
J. R. S. Blair, B. W. Peyton, An introduction to chordal graphs
and clique trees, in: A. George, J. R. Gilbert, J. W. H. Liu
(Eds.), Graph Theory and Sparse Matrix Computation,
IMA Vol. Math. Appl. 56, Springer, New York, 1993, pp. 1--29.

\bibitem{BHT}
T. B\"ohme, J. Harant, M. Tk\'a\v{c},
More than one tough chordal planar graphs are Hamiltonian,
J. Graph Theory 32 (1999), 405--410.

\bibitem{BHJV}
H. J. Broersma, J. van den Heuvel, H. A. Jung, H. J. Veldman,
Long paths and cycles in tough graphs,
Graphs Combin. 9 (1993), 3--17.




\bibitem{CJKL}
G. Chen, M. S. Jacobson, A. E. K\'ezdy, J. Lehel,
Tough enough chordal graphs are Hamiltonian,
Networks 31 (1998), 29--38.


\bibitem{C26}
Q. Y. Chen, \href{https://github.com/canghaimeng/Euler/blob/664e970bd90157172754b5ef2787d89acc049f19/examples/nikoghosyan/paper.pdf}
{Hamilton cycles in $1$-tough graphs with no induced
$P_4\cup P_1$}, GitHub, 2026.

\bibitem{C}
V. Chv\'atal, Tough graphs and Hamiltonian circuits,
Discrete Math. 5 (1973), 215--228.

\bibitem{EJKS}
H. Enomoto, B. Jackson, P. Katerinis, A. Saito,
Toughness and the existence of $k$-factors,
J. Graph Theory 9 (1985), 87--95.

\bibitem{FL26}
A. Fan, R. Liu, A proof of the Ota-Sanka conjecture on Hamilton cycles,
arXiv:2612.05315v1, 2026.

\bibitem{G}
F. Gavril, The intersection graphs of subtrees in trees are
exactly the chordal graphs,
J. Combin. Theory Ser. B 16 (1974), 47--56.

\bibitem{H35}
P. Hall, On representatives of subsets,
J. Lond. Math. Soc. 10 (1935), 26--30.

\bibitem{H26}
X. Huang, A necessary and sufficient Hall condition for
hypergraphs, \mbox{arXiv:2608.10193v2}, 2026.

\bibitem{J}
H. A. Jung, On a class of posets and the corresponding
comparability graphs,
J. Combin. Theory Ser. B 24 (1978), 125--133.

\bibitem{KK}
A. Kabela, T. Kaiser, 10-tough chordal graphs are Hamiltonian,
J. Combin. Theory Ser. B 122 (2017), 417--427.

\bibitem{L26}
F. Liu, Every $2k$-connected $(P_2\cup kP_1)$-free
graph with toughness greater than one is Hamiltonian-connected,
Bull. Korean Math. Soc. 63 (2026), 881--889.

\bibitem{LWZ}
Y. Lu, Q. Wu, Q. Zhou, Hamiltonian cycles in 7-tough
$(P_4\cup P_1)$-free graphs,
\mbox{arXiv:2607.19862}, 2026.

\bibitem{N13}
Zh. G. Nikoghosyan, Disconnected forbidden subgraphs,
toughness and Hamilton cycles,
ISRN Combinatorics 2013 (2013), Article ID 673971.

\bibitem{OS}
K. Ota, M. Sanka, Hamiltonian cycles in 2-tough
$2K_2$-free graphs,
J. Graph Theory 101 (2022), 769--781.

\bibitem{SU}
E. R. Scheinerman, D. H. Ullman,
Fractional Graph Theory: A Rational Approach to the Theory
of Graphs, John Wiley \& Sons, New York, 1997.

\bibitem{SV26a}
L. Segal, J. Verstraete, Logarithmic circumference in tough graphs,
\mbox{arXiv:2609.16083}, 2026.

\bibitem{SV26b}
L. Segal, J. Verstraete, Polynomial length cycles in tough graphs,
\mbox{arXiv:2609.16398v2}, 2026.

\bibitem{S20}
S. Shan, Hamiltonian cycles in $3$-tough $2K_2$-free graphs,
J. Graph Theory 94 (2020), 349--363.

\bibitem{S21}
S. Shan, Hamiltonian cycles in tough $(P_2\cup P_3)$-free graphs,
Electron. J. Combin. 28 (2021), no. 1, Paper No. P1.36.

\bibitem{S26}
S. Shan, Long cycles in $2$-connected tough graphs,
arXiv:2609.12135, 2026.

\bibitem{W}
Z. Wang, Toughness bounds for fractional Hamiltonicity and
resistance positivity,
\mbox{arXiv:2609.03412v1}, 2026.

\bibitem{XLZ}
L. Xu, C. Li, B. Zhou, Hamiltonicity of $1$-tough
$(P_2\cup kP_1)$-free graphs,
Discrete Math. 347 (2024), no. 2, 113755.

%\bibitem{ZBW22}
%W. Zheng, H. Broersma, L. Wang, Toughness, forbidden subgraphs,
%and hamiltonian-connected graphs,
%Discuss. Math. Graph Theory 42 (2022), no. 1, 187--196.
	\end{thebibliography}
\end{document}